\documentclass[11pt]{article}
\usepackage[T1]{fontenc}
\usepackage{lmodern}
\usepackage[margin=0.85in]{geometry}
\usepackage{amsmath,amssymb,amsthm}
\usepackage[hidelinks]{hyperref}
\usepackage{microtype}
\hypersetup{
  pdftitle={Inequivalent Abelian Squares and the Restricted Sum--Difference Exponent},
  pdfauthor={Yuan Song},
  pdfkeywords={Abelian squares, combinatorics on words, Parikh vectors, restricted sum-difference sets}
}

\newtheorem{theorem}{Theorem}[section]
\newtheorem{proposition}[theorem]{Proposition}
\newtheorem{lemma}[theorem]{Lemma}
\newtheorem{corollary}[theorem]{Corollary}

\title{Inequivalent Abelian Squares and the\\
Restricted Sum--Difference Exponent}
\author{Yuan Song\\[0.5em]
  \small LMIB, School of Mathematical Sciences, Beihang University\\
  \small Beijing 102206, China\\[0.2em]
  \small \textit{Email:} \href{mailto:yuan.song@buaa.edu.cn}
  {\texttt{yuan.song@buaa.edu.cn}}
}
\date{}

\begin{document}
\maketitle
\begin{abstract}
Let $M_\sigma(n)$ be the maximum number of inequivalent Abelian squares in a word of length $n$ over an alphabet of size $\sigma$. We prove that, for $\sigma\ge2$, the growth exponent
$$
\lim_{n\to\infty}\frac{\log M_\sigma(n)}{\log n}
$$
is independent of the alphabet size and equals the optimal restricted sum--difference exponent $C_{3b}$. In particular, for every $\sigma\ge2$ and all sufficiently large $n$,
$$
n^{1.77898}\le M_\sigma(n)\le(n-1)^{1.82635}.
$$
This disproves the conjectured upper bound of $O(n^{3/2})$ even for binary words.

\end{abstract}

\section{Introduction}

We study the maximum number $M_\sigma(n)$ of inequivalent Abelian squares in a word of length $n$ over an alphabet of size $\sigma$. Kociumaka, Radoszewski, Rytter and Wale\'n~\cite{KRRT} studied the maximum number of Abelian squares counted both as distinct words and up to Abelian equivalence. For $\sigma\ge2$, they proved that the maximum in the former case is $\Theta(n^2)$, whereas in the latter case
$$
M_\sigma(n)=\Omega(n^{3/2}),\qquad M_\sigma(n)\le(n-1)^{11/6}.
$$
They conjectured that $M_\sigma(n)=\Theta(n^{3/2})$~\cite[Hypothesis~7.1]{KRRT}. The conjectured upper bound had already been proposed by Fici and Rytter~\cite[Conjecture~3]{Fici} and was later restated by Fici, Mignosi and Shallit~\cite[Conjecture~28]{FMS}.

The upper bound of Kociumaka et al. follows from applying the restricted sum--difference inequality of Katz and Tao~\cite{KatzTao} to prefix Parikh vectors. In fact, their argument directly gives $M_\sigma(n)\le(n-1)^{C_{3b}}$, where $C_{3b}$ is the optimal restricted sum--difference exponent. This exponent arises naturally in additive combinatorics and is closely related to the arithmetic Kakeya conjecture~\cite{GreenRuzsa}. Tomar~\cite{Tomar} improved the upper bound on $C_{3b}$ from $11/6$ to $1.8273$, and Farnamfar~\cite{Farnamfar} further improved it to $1.82635$. Consequently, $M_\sigma(n)\le(n-1)^{1.82635}$.

The corresponding lower bound is less straightforward. Kociumaka et al.~\cite[Remark~3.4]{KRRT} observed that Ruzsa's construction for the sum--difference problem did not seem to adapt to Abelian squares. An Abelian square corresponds to three prefix Parikh vectors in arithmetic progression, and its equivalence class is determined by their common difference. The main difficulty is that all these progressions must lie on a single coordinatewise nondecreasing lattice path.

We overcome this difficulty by using a random linear projection over a finite field to preserve a positive proportion of the distinct differences. We then construct a sequence of lattice points in the plane that is strictly increasing in both coordinates and contains three-term arithmetic progressions with pairwise distinct common differences modulo a prime. A recursive construction, together with Cartesian powers, yields a matching lower exponent for binary words. Combining this with the upper bound, we obtain
$$
\lim_{n\to\infty}\frac{\log M_\sigma(n)}{\log n}=C_{3b}
$$
for every $\sigma\ge2$. Since $C_{3b}>3/2$, this disproves the Abelian-square part of \cite[Hypothesis~7.1]{KRRT}.

\medskip
\noindent\textbf{Note on independent work.}
By November~4, 2026, a private draft of this paper already
contained the main theorem and its proof. The author subsequently became aware of a Lean proof of the
same result by wispiANt~\cite{wispiANt}.
The results and proofs presented in this paper were obtained
independently of that work.
\section{Preliminaries}

For a positive integer $\sigma$, let $\Sigma_\sigma=\{0,\ldots,\sigma-1\}$ be an alphabet and let $\varepsilon$ denote the empty word. A word $u$ is a factor of $w$ if $w=xuy$ for some possibly empty words $x,y$. If $x$ can be chosen to be $\varepsilon$, then $u$ is a prefix of $w$. The Parikh vector of a word $u$ over $\Sigma_\sigma$ is $\Psi(u)=(|u|_0,\ldots,|u|_{\sigma-1})$, where $|u|_i$ is the number of occurrences of $i$ in $u$.

A word $uv$ with $u,v\ne\varepsilon$ is an \emph{Abelian square} if $\Psi(u)=\Psi(v)$. Two Abelian squares are \emph{equivalent} if they have the same Parikh vector. Since $\Psi(uv)=2\Psi(u)$ whenever $\Psi(u)=\Psi(v)$, the equivalence class of an Abelian square is determined by the Parikh vector of its first half. For a positive integer $n$, define
$$
M_\sigma(n)=\max_{w\in\Sigma_\sigma^n}
\left|\left\{\Psi(u):uv\text{ is a factor of }w,\ 
u,v\ne\varepsilon,\ \Psi(u)=\Psi(v)\right\}\right|.
$$
Appending letters preserves all existing factors, so $M_\sigma(n)$ is nondecreasing in $n$. Moreover, $M_\sigma(n)\ge M_2(n)$ for every $\sigma\ge2$.

For a positive integer $d$, let $E,F\subseteq\mathbb Z^d$ be finite and nonempty, and let $\varnothing\ne G\subseteq E\times F$. Define
$$
S_G=\{e+f:(e,f)\in G\},\qquad
D_G=\{f-e:(e,f)\in G\},
$$
and let $N_G=\max\{|E|,|F|,|S_G|\}$. The restricted sum--difference exponent is
$$
C_{3b}=\sup\frac{\log|D_G|}{\log N_G},
$$
where the supremum is taken over all $d,E,F,G$ as above with $N_G\ge2$.

The supremum is unchanged if we require the differences $f-e$, $(e,f)\in G$, to be pairwise distinct, since retaining one pair for each difference preserves $|D_G|$ and cannot increase $N_G$. This definition agrees with the usual one over $\mathbb R$, since every finitely generated subgroup of $(\mathbb R,+)$ is free abelian of finite rank, and conversely every $\mathbb Z^d$ embeds into $(\mathbb R,+)$.

\begin{corollary}[{From Lemm~\cite[Theorem~2.1]{Lemm}}]
\label{cor:lemm}
$C_{3b}>1.77898$.
\end{corollary}
\begin{proof}
By the equivalence above, Lemm's theorem gives $C_{3b}\ge\alpha$ for some $\alpha>1.77898$.
\end{proof}

\begin{corollary}[{From Farnamfar~\cite[Theorem~1]{Farnamfar}}]
\label{cor:farnamfar}
$C_{3b}<1.82635$.
\end{corollary}
\begin{proof}
Farnamfar's theorem gives
$$
C_{3b}\le\frac{209357544569848128}{114631769327023765}
<1.82635.
$$
\end{proof}

\section{The main theorem}
Let $w=w_1\cdots w_n$ be a word and let $P_i$ be the Parikh vector
of its prefix of length $i$, with $P_0=0$. For $0\le i<j<k\le n$,
the factors $w_{i+1}\cdots w_j$ and $w_{j+1}\cdots w_k$ form the
two halves of an Abelian square if and only if
$$
P_j-P_i=P_k-P_j.
$$
In other words, $P_i,P_j,P_k$ form a three-term arithmetic
progression. Its common difference is the Parikh vector of either
half, and $P_k-P_i$ is the Parikh vector of the whole square.
Thus two such squares are equivalent if and only if the corresponding
progressions have the same common difference.

For a binary word, the prefix Parikh vectors trace a lattice path
from the origin with steps $(1,0)$ and $(0,1)$. To prove the lower
bound, we will construct such a path containing many three-term
arithmetic progressions with distinct common differences. Given
$E,F,G$ as in Section~2, we first project the vectors to two
coordinates. The first coordinate will help us order the points
along the path, while the two coordinates together will distinguish
the common differences.

\begin{lemma}\label{lem:selection}
Let $d\ge1$, let $E,F\subseteq\mathbb Z^d$ be finite and nonempty,
and let $\varnothing\ne G\subseteq E\times F$ have pairwise distinct
differences $f-e$. Let $N\ge N_G$ be an integer such that every
coordinate of every vector in $E\cup F\cup S_G$ has absolute value
at most $N$. Then, for every prime $p$ with $8N<p<16N$,
there exist a linear map $T:\mathbb F_p^d\to\mathbb F_p^2$ and
a subset $G'\subseteq G$ with $|G'|>|G|/2$ having the following
properties. For $v\in\mathbb Z^d$, let $a_v,b_v\in\{0,\ldots,p-1\}$
be the integer representatives of the coordinates of $T(v\bmod p)$.
For any $(e,f),(e',f')\in G'$,
$$
a_e=a_{e'}\ \Longrightarrow\ e=e',\qquad
a_f=a_{f'}\ \Longrightarrow\ f=f',\qquad
a_{e+f}=a_{e'+f'}\ \Longrightarrow\ e+f=e'+f'.
$$
Moreover, the vectors $(a_f-a_e,b_f-b_e)$, $(e,f)\in G'$, are
pairwise distinct modulo $p$.
\end{lemma}

\begin{proof}
Choose the two rows of the matrix of $T$ independently and uniformly
from $\mathbb F_p^d$. For any nonzero $z\in\mathbb F_p^d$, the dot
product of either row with $z$ is uniform on $\mathbb F_p$, since
at least one coordinate of $z$ is nonzero.

Fix $(e,f)\in G$. We discard this pair if some other vector in $E$
has first coordinate $a_e$ under $T$, or if the analogous event
occurs for $f$ in $F$ or for $e+f$ in $S_G$. Distinct vectors in
any one of these sets remain distinct modulo $p$, since their
coordinates differ by at most $2N<p$. Each comparison therefore
gives equality with probability $1/p$. There are at most $N-1$
comparisons in each set, so the probability of discarding $(e,f)$
is at most $3(N-1)/p$.

For two distinct pairs $(e,f),(e',f')\in G$, the vector
$(f-e)-(f'-e')$ is nonzero and each of its coordinates has absolute
value at most $4N<p$. The two differences therefore have the same
image under $T$ with probability $1/p^2$. Among the remaining pairs
we keep just one for each image. If $s$ pairs have the same image,
this removes $s-1\le\binom{s}{2}$ pairs.

Thus the expected total number of discarded pairs is at most
$$
\frac{3(N-1)|G|}{p}+\frac{1}{p^2}\binom{|G|}{2}
<\left(\frac38+\frac1{128}\right)|G|<\frac{|G|}{2},
$$
where we used $p>8N$ and $|G|\le N^2$. For some choice of $T$,
the remaining set $G'$ therefore has the required properties.
\end{proof}

The next lemma shows how to obtain many progressions from a single
finite set of points. At each step we scale the current set and
replace each point by a translated copy of the original set.
The spacing keeps these copies in order, and the congruence
condition lets us recover the common difference chosen at the
last step.

\begin{lemma}\label{lem:realization}
Let $p,q,k$ be positive integers with $p\ge2$ and $p\mid q$.
Let $V\subseteq[0,p(q-1)]^2\cap\mathbb Z^2$ be a set whose points
can be ordered so that both coordinates increase by at least $p$
between consecutive points. Suppose that $V$ contains $k$ three-term
arithmetic progressions in this order whose common differences are
pairwise distinct modulo $p$. Then, for every integer $m\ge1$,
$$
M_2(2pq^m)\ge k^m.
$$
\end{lemma}

\begin{proof}
Let $V_1=V$ and, for $m\ge1$, let
$$
V_{m+1}=\{qu+v:u\in V_m,\ v\in V\}.
$$
We first show by induction that $V_m$ lies in $[0,p(q^m-1)]^2$
and admits an ordering with the same spacing as $V$. This holds
for $m=1$. If it holds for $m$, each coordinate of a point of
$V_{m+1}$ is at most $qp(q^m-1)+p(q-1)=p(q^{m+1}-1)$.
Order the copies $qu+V$ according to the order of $u$ in $V_m$,
and use the original order within each copy. From the last point
of one copy to the first point of the next, each coordinate
increases by at least $qp-p(q-1)=p$.

We next show that $V_m$ contains increasing three-term progressions
with at least $k^m$ distinct common differences in $\mathbb Z^2$.
This holds for $V_1$ by assumption.
Given an increasing progression $u_0,u_1,u_2$ in $V_m$ with
common difference $d$ and one of the $k$ chosen progressions
$v_0,v_1,v_2$ in $V$ with common difference $e$, the points
$$
qu_0+v_0,\quad qu_1+v_1,\quad qu_2+v_2
$$
form an increasing progression in $V_{m+1}$ with common difference
$qd+e$. Since $p\mid q$, reducing this vector modulo $p$ identifies
$e$ uniquely among the $k$ choices. Subtracting $e$ and dividing
by $q$ then recovers $d$. Thus each step multiplies the number
of distinct common differences by at least $k$.

Starting at the origin, visit the points of $V_m$ in order, using
only steps $(1,0)$ and $(0,1)$. Record these steps as $0$ and $1$,
respectively. The resulting word has length at most $2p(q^m-1)$,
and all points of $V_m$ occur as prefix Parikh vectors. The
progressions give at least $k^m$ inequivalent Abelian squares.
Appending zeros gives a word of length $2pq^m$.
\end{proof}

\begin{proposition}\label{prop:lower}
Under the hypotheses of Lemma~\ref{lem:selection}, we have
$$
\liminf_{n\to\infty}\frac{\log M_2(n)}{\log n}
\ge \frac{\log(|G|/2)}{\log(288N)}.
$$
\end{proposition}

\begin{proof}
By Bertrand's postulate, there is a prime $p$ with $8N<p<16N$.
Choose $T$ and $G'$ as in Lemma~\ref{lem:selection}, and let
$a_v,b_v$ be the integer representatives specified there.
For $v\in E\cup F$, let
$$
x_v=(3p\,a_v+b_v,\ (3p+1)a_v+b_v).
$$
The coefficients of $a_v$ ensure that increasing $a_v$ increases
both coordinates, regardless of $b_v$. For each $(e,f)\in G'$,
the midpoint of $2x_e$ and $2x_f$ is $x_e+x_f$. Translating this
midpoint by $h$ and the last point by $2h$ preserves the midpoint
relation and allows us to order the three groups of points
separately. Let $h=(6p^2,6p^2)$ and let $V$ consist of all points
in the progressions
$$
2x_e,\qquad h+x_e+x_f,\qquad 2h+2x_f,
\qquad (e,f)\in G'.
$$
Their common differences are $h+x_f-x_e$. Since
$x_v\equiv(b_v,a_v+b_v)\pmod p$ and the map
$(a,b)\mapsto(b,a+b)$ is invertible over $\mathbb F_p$,
these differences are pairwise distinct modulo $p$ by
Lemma~\ref{lem:selection}.

We verify the size and spacing conditions of
Lemma~\ref{lem:realization} with $q=18p$. Each coordinate of
$x_v$ lies between $0$ and $(3p+2)(p-1)<3p^2-p$.
Before translation, each coordinate of a point of any of the
three groups lies in $[0,6p^2-2p]$. The translations by $0,h,2h$
therefore leave a gap of at least $2p$ between successive groups
in each coordinate. The largest coordinate is at most
$18p^2-2p<p(q-1)$.

Within the first and last groups, order the distinct points by
$a_e$ and $a_f$, respectively. These values distinguish distinct
endpoints by Lemma~\ref{lem:selection}. Whenever $a_v$ increases,
each coordinate of $x_v$ increases by at least $3p-(p-1)>p$.

For the middle group, order the pairs lexicographically by
$(a_e+a_f,b_e+b_f)$, using ordinary integer sums, and keep each
point only once. If $a_e+a_f$ increases, each coordinate of the
midpoint increases by at least $3p-2(p-1)=p+2$. If two pairs
have the same value of $a_e+a_f$, linearity modulo $p$ gives
$a_{e+f}=a_{e'+f'}$. Lemma~\ref{lem:selection} then gives
$e+f=e'+f'$, so $b_e+b_f\equiv b_{e'}+b_{f'}\pmod p$.
Consequently, for distinct midpoints with equal first sums,
the second sums differ by at least $p$, as do both coordinates
of the midpoints.

Lemma~\ref{lem:realization} now gives $M_2(2pq^m)\ge |G'|^m$
for every $m\ge1$. For each sufficiently large $n$, choose $m$
so that $2pq^m\le n<2pq^{m+1}$. By monotonicity,
$M_2(n)\ge |G'|^m$. Since $p$ and $q$ are fixed, we have
$m/\log n\to 1/\log q$ as $n\to\infty$. Hence
$$
\liminf_{n\to\infty}\frac{\log M_2(n)}{\log n}
\ge\frac{\log |G'|}{\log q}
\ge\frac{\log |G'|}{\log(288N)}
>\frac{\log(|G|/2)}{\log(288N)},
$$
where $q=18p<288N$ and $|G'|>|G|/2$.
\end{proof}

\begin{theorem}\label{thm:main}
For every $\sigma\ge2$,
$$
\lim_{n\to\infty}\frac{\log M_\sigma(n)}{\log n}=C_{3b}.
$$
In particular, for all sufficiently large $n$ and every $\sigma\ge2$,
$$
n^{1.77898}\le M_\sigma(n)\le(n-1)^{1.82635}.
$$
\end{theorem}

\begin{proof}
For $n\ge3$, the argument of Kociumaka et al.~\cite[proof of Theorem~3.3]{KRRT} gives $M_\sigma(n)\le(n-1)^{C_{3b}}$ by
applying the defining inequality for $C_{3b}$ to the endpoint
pairs $(P_i,P_k)$, since $P_i+P_k=2P_j$ and each of $i,j,k$
has at most $n-1$ possible values.

For the lower bound, it suffices to consider binary words, since
$M_\sigma(n)\ge M_2(n)$ for every $\sigma\ge2$. Fix $d\ge1$,
finite nonempty sets $E,F\subseteq\mathbb Z^d$, and a nonempty
$G\subseteq E\times F$ with $N_G\ge2$ and pairwise distinct
differences. We will show that
$$
\liminf_{n\to\infty}\frac{\log M_2(n)}{\log n}
\ge\frac{\log |G|}{\log N_G}.
$$

The idea is to take a Cartesian power before applying
Proposition~\ref{prop:lower}. This multiplies both $\log |G|$
and $\log N_G$ by the same factor, whereas the losses $\log 2$
and $\log 288$ in the proposition occur only once.

For an integer $t\ge1$, identify $(\mathbb Z^d)^t$ with
$\mathbb Z^{dt}$ and let
$$
G_t=\bigl\{((e_1,\ldots,e_t),(f_1,\ldots,f_t)):
(e_r,f_r)\in G\text{ for }1\le r\le t\bigr\}
\subseteq E^t\times F^t.
$$
Since sums and differences are taken separately in each block,
$S_{G_t}=S_G^t$ and
$D_{G_t}=D_G^t$. In particular,
$$
N_{G_t}=N_G^t,\qquad |D_{G_t}|=|G|^t=|G_t|.
$$
Thus the differences remain pairwise distinct. Moreover, every
coordinate of a vector in $E^t\cup F^t\cup S_{G_t}$ is a coordinate
of a vector in the fixed set $E\cup F\cup S_G$. Since $N_G\ge2$,
all these coordinates have absolute value at most $N_G^t$ for
all sufficiently large $t$.

For each such $t$, Proposition~\ref{prop:lower} with $N=N_G^t$
gives
$$
\liminf_{n\to\infty}\frac{\log M_2(n)}{\log n}
\ge \frac{t\log |G|-\log 2}{t\log N_G+\log 288}.
$$
The left-hand side is independent of $t$. Letting $t\to\infty$
gives the desired lower bound $\log|G|/\log N_G$. Since
$|G|=|D_G|$, taking the supremum over all such $d,E,F,G$ yields
$$
\liminf_{n\to\infty}\frac{\log M_2(n)}{\log n}\ge C_{3b}.
$$
Together with $M_2(n)\le M_\sigma(n)\le(n-1)^{C_{3b}}$, this
proves the asserted limit.

Finally, Corollary~\ref{cor:lemm} gives $C_{3b}>1.77898$, so
$M_2(n)\ge n^{1.77898}$ for all sufficiently large $n$.
The numerical bounds now follow from $M_2(n)\le M_\sigma(n)$,
the upper bound above and Corollary~\ref{cor:farnamfar}.
\end{proof}

\section*{Declaration of generative AI and AI-assisted technologies\\in the manuscript preparation process}

In a series of exchanges with ChatGPT (GPT-6 Pro, OpenAI), I explored
possible constructions and developed an initial proof. After
reconstructing the proof myself, I used the same tool to help check
the revised arguments and polish the exposition. I reviewed and
edited the manuscript and take full responsibility for its content,
including the correctness of the proofs.

\end{document}